\documentclass[11pt]{article}

\usepackage[T1]{fontenc}
\usepackage{lmodern}
\usepackage{amsmath,amssymb,amsthm}
\usepackage[a4paper,margin=27mm]{geometry}
\usepackage{microtype}
\usepackage[colorlinks=true,linkcolor=blue,citecolor=blue,urlcolor=blue]{hyperref}

\newtheorem{theorem}{Theorem}
\newtheorem{lemma}[theorem]{Lemma}
\newtheorem{remark}[theorem]{Remark}
\newtheorem{corollary}[theorem]{Corollary}

\newcommand{\F}{\mathbb{F}}
\newcommand{\Q}{\mathbb Q}
\newcommand{\Qbar}{\tilde{\mathbb Q}}
\newcommand{\Gal}{\operatorname{Gal}}
\newcommand{\Hom}{\operatorname{Hom}}

\newcommand{\UU}{\boldsymbol U}
\newcommand{\uu}{\boldsymbol u}
\newcommand{\Fw}{\hat{F}_{\omega}}
\newcommand{\M}{\mathrm{M}}
\newcommand{\id}{\operatorname{id}}

\title{Solutions to some open problems in Field Arithmetic}

\author{
Sela Fried\\
Department of Computer Science, Israel Academic College\\
Ramat Gan, Israel\\
\texttt{friedsela@gmail.com}
}
\date{}

\begin{document}
\maketitle

\begin{abstract}
We provide answers to some open problems posed
by Fried and Jarden in \emph{Field Arithmetic}.
We prove that every finite group $G$ regular over a finite
field $K$ can be realized as the Galois group of an
$X$-stable polynomial in $K[T,X]$, thus resolving
Problem~36.2.3.
We also construct a minimal PAC field of characteristic
zero, thereby resolving Problem~36.2.1.
Furthermore, we establish a connection between
Problems~36.2.1 and~36.2.2(b).
Finally, we prove that the free profinite group of countably infinite rank
admits a noninjective Melnikov self-cover, thereby settling Problem~36.2.26 in the negative.
\end{abstract}

\section{Introduction}

In the concluding chapter of the fourth edition of
\emph{Field Arithmetic} \cite{FA}, Fried and Jarden
present a collection of open problems concerning various
aspects of field arithmetic. The purpose of this work
is to provide solutions to some of these problems and
to establish connections between them.
Throughout, problem numbers refer to the fourth edition
of \cite{FA}.

\paragraph{Problem 36.2.3: Stable polynomials.}
Let $K$ be a finite field and let $G$ be a finite group
regular over $K$. Problem~36.2.3 asks whether there
exists an $X$-stable polynomial $h\in K[T,X]$ such that
\[
    \Gal(h(T,X),K(T))\cong G.
\]
In Theorem~\ref{thm:finite}, we answer this question
in the affirmative. In fact, the polynomial $h$ may
be chosen to be Galois with respect to $X$.

\paragraph{Problem 36.2.1: Minimal PAC fields.}
Recall (e.g., \cite[p.~203]{FA}) that a field $K$ is
\emph{pseudo algebraically closed} (PAC) if every
nonempty absolutely irreducible variety defined over $K$
has a $K$-rational point. A PAC field is \emph{minimal}
if no proper subfield of it is PAC.

Since finite fields are not PAC, whereas every infinite
algebraic extension of a finite field is PAC
\cite[Corollary~12.2.4]{FA}, for any two primes $p$
and $\ell$, the field
\[
    K=\bigcup_{n\geq0}\F_{p^{\ell^n}}
\]
is a minimal PAC field, since it is infinite and every
proper subfield of it is finite.

Problem~36.2.1 asks whether there exists a minimal
PAC field which is not an algebraic extension of a
finite field. In Theorem~\ref{thm:main}, we answer
this question in the affirmative by constructing a
PAC field of characteristic zero whose proper subfields
form an ascending chain of number fields.

\paragraph{Problem 36.2.2(b): Henselian closures.}
This problem asks whether there exists an infinite field
of finite transcendence degree over its prime field
which is neither formally real nor PAC and all of whose
Henselian closures are separably closed.

In Theorem~\ref{thm:connection}, we prove that every
minimal PAC field has finite transcendence degree over
its prime field. As a consequence, we show that a
positive-characteristic solution to Problem~36.2.1
would also yield a solution to Problem~36.2.2(b).

\paragraph{Problem 36.2.26: Melnikov covers.}
This problem asks whether any two Melnikov covers
of the free profinite group of countably infinite
rank onto itself are equivalent.
In Corollary~\ref{cor:selfcover}, we answer this
question in the negative by constructing a
noninjective Melnikov self-cover.

\section{Stable polynomials}

Let $K$ be a field and let $G$ be a profinite group. Following \cite[Section~18.2]{FA}, we say that $G$ is \emph{regular over $K$} if there exist
algebraically independent elements $t_1,\ldots,t_r$ over $K$
such that $K(\mathbf t)$ has a Galois extension $F$ which is
regular over $K$ with $\Gal(F/K(\mathbf t))\cong G$, where we write $\mathbf t = (t_1,\ldots,t_r)$. Let $T_1,\ldots,T_r$ be indeterminates and write $\mathbf T = (T_1,\ldots,T_r)$. Let $f\in K[\mathbf T,X]$ be an irreducible polynomial,
separable with respect to $X$. We say that $f$ is \emph{$X$-stable over $K$} if
\[
\Gal(f(\mathbf T,X),K(\mathbf T))
\cong
\Gal(f(\mathbf T,X),L(\mathbf T))
\]
for every extension $L$ of $K$.

\begin{theorem}\label{thm:finite}
Let $K$ be a finite field and let $G$ be a finite $K$-regular group.
Then there is an $X$-stable polynomial $h\in K[T,X]$, Galois
with respect to $X$, such that
$\Gal(h(T,X),K(T))\cong G$.
\end{theorem}

\begin{proof}
Write $K=\F_q$ and $n=|G|$. By \cite[Remark~18.2.2]{FA},
there exist indeterminates $U_1,\ldots,U_r$ and an $X$-stable
polynomial $f(\mathbf U,X)\in K[\mathbf U,X]$, where
$\mathbf U=(U_1,\ldots,U_r)$, whose splitting field $E$ over
$K(\mathbf U)$ is regular over $K$ and satisfies
$\Gal(E/K(\mathbf U))\cong G$. Let $T$ be transcendental over $E$ and set
$L=K(T)$ and $L'=\F_{q^n}(T)$.
By \cite[Theorem 14.4.2]{FA}, $L$ is Hilbertian. Furthermore, the extension $L'/L$ is finite of degree $n$ and separable. The splitting field of $f(\mathbf U,X)$ over $L(\mathbf U)$
is $E(T)$. Since $f$ is $X$-stable over $K$, we have
\[
\Gal(E(T)/L(\mathbf U))
\cong\Gal(E/K(\mathbf U))
\cong G.
\]
Since $E/K$ is regular and $T$ is transcendental over $E$,
it follows from \cite[Corollary~3.4.8(a)]{FA} that $E(T)/L$
is regular. By \cite[Remark~18.2.2]{FA}, since $f(\mathbf U,X)$ is $X$-stable over $K$, it is
also $X$-stable over $L$.  Applying \cite[Lemma~5.1]{FJ1976} to $L$, $f$, and $L'$, we obtain
a Hilbert set $H\subseteq L^r$ such that for every
$\boldsymbol a\in H$,
\[
\Gal(f(\boldsymbol a,X),L)
\cong \Gal(f(\boldsymbol a,X),L')
\cong G.
\]
Since $L$ is Hilbertian, choose $\boldsymbol a\in H$ and let
$F$ be the splitting field of $f(\boldsymbol a,X)$ over $L$.
Then $F/L$ is Galois of degree $n$ and, by the same lemma,
$F$ and $L'$ are linearly disjoint over $L$. Hence,
\begin{equation}\label{eq:disjoint}
F\cap\F_{q^n}(T)=K(T).
\end{equation}
Let $N$ be the algebraic closure of $K$ in $F$.
Since $F/K(T)$ is finite and $T$ is transcendental over $N$,
the extension $N/K$ is finite. Write $N=\F_{q^d}$.
The tower
$K(T)\subseteq N(T)\subseteq F$
gives
\[
d=[N(T):K(T)]\mid [F:K(T)]=n.
\]
Thus, $N\subseteq\F_{q^n}$, and \eqref{eq:disjoint} yields
\[
N(T)\subseteq F\cap\F_{q^n}(T)=K(T).
\]
It follows that $N=K$. Thus, $K$ is algebraically closed in $F$. Since $K$ is perfect,
$F/K$ is regular. Choose a primitive element $\beta\in F$, integral over
$K[T]$, such that $F=K(T)(\beta)$. Let $h(T,X)$ be the  minimal polynomial of $\beta$
over $K(T)$. Since $K[T]$ is integrally closed, $h\in K[T,X]$.
By \cite[Remark~18.2.2]{FA}, $h$ is $X$-stable over $K$,
Galois with respect to $X$, and satisfies $\Gal(h(T,X),K(T))\cong G$.
\end{proof}

\section{Minimal PAC fields}

Throughout, $\Qbar$ denotes a fixed algebraic closure
of $\Q$, and all number fields are regarded as subfields
of $\Qbar$. We write $S_d$ for the symmetric group on $d$ letters. For a field embedding $\sigma:K\to L$ and
a polynomial $f\in K[X_1,\ldots,X_r]$, we denote by 
$f^\sigma$ the polynomial in $ L[X_1,\ldots,X_r]$ obtained
by applying $\sigma$ to the coefficients of $f$.

Following \cite[p.\ 653]{FJ1978}, a finitely generated regular
extension $F/K$ is said to be \emph{symmetrically stable}
if it admits a separating transcendence basis
$\mathbf t=(t_1,\ldots,t_r)$ such that the Galois closure
$\hat F$ of $F/K(\mathbf t)$ is regular over $K$ and
$\Gal(\hat F/K(\mathbf t))\cong S_d$, where $d=[F:K(\mathbf t)]$.
A field $K$ is said to be \emph{symmetrically stable}
if every finitely generated regular extension of $K$
is symmetrically stable.

\begin{lemma}\label{l1}
Let $E$ be a number field and let $C$ be an absolutely irreducible
affine curve over $E$. Then there exists a number field $L$ containing $E$ such that $C(L)\ne\emptyset$ and $\Q(b)=L$ for every $b\in L\setminus E$.
\end{lemma}

\begin{proof}
If $C(E)\ne\emptyset$, take $L=E$. Thus, we assume that
$C(E)=\emptyset$. Since $E$ is of characteristic zero, by
\cite[Theorem~3.4]{FJ1978}, it is
symmetrically stable. Since $E(C)/E$ is a finitely
generated regular extension of transcendence degree one,
there exists an element $t\in E(C)$, transcendental over $E$, such that the Galois closure $\hat F$ of $E(C)/E(t)$ is
regular over $E$ and \begin{equation}\label{e1}
\Gal(\hat F/E(t))\cong S_d,    
\end{equation}
where $d=[E(C):E(t)]$.
Let $\alpha\in E(C)$ be a primitive element of $E(C)/E(t)$ so that $E(C)=E(t,\alpha)$ and let $f(T,X)\in E[T,X]$ be an irreducible polynomial such that $f(t,\alpha)=0$
and $\deg_X f=d$. Necessarily, $d\geq2$. Indeed, otherwise $E(C)=E(t)$ and therefore $C$ and the affine line are birational over $E$. Since $E$ is infinite, $C$ has infinitely many
$E$-rational points, contradicting $C(E)=\emptyset$. 

Let $V$ be the affine plane curve defined by $f(T,X)=0$.
Since $E(V)\cong E(C)$ over $E$, by
\cite[Lemma~33.4.2]{Stacks}, there exist nonempty open
subsets $U\subseteq V$ and $W\subseteq C$ that are
isomorphic over $E$.
Since $V\setminus U$ consists of finitely many closed
points, there exists a nonzero polynomial $D(T)\in E[T]$
such that
\[
    \{(a,\beta)\in V(\Qbar):D(a)\ne0\}
    \subseteq U(\Qbar).
\]
It follows that, whenever $a\in E$ and $\beta\in\Qbar$
satisfy $D(a)\ne0$ and $f(a,\beta)=0$, we have
$(a,\beta)\in U(E(\beta))$ and therefore
$C(E(\beta))\ne\emptyset$. Replacing $D$ by a suitable nonzero multiple,
we may assume that $D(a)\ne0$ also implies that
$f(a,X)$ is separable and has degree $d$.

Let $M$ be the Galois closure of $E/\Q$. Let
$\Sigma=\Hom_{\Q}(E,M)$ and $m=[E:\Q]$. We have $|\Sigma|=m$. Denote by
$\iota\in\Sigma$ the inclusion of $E$ into $M$.
Let $e_1,\ldots,e_m$ be a $\Q$-basis of $E$ and
let $\UU=(U_1,\ldots,U_m)$ be indeterminates.
For $\sigma\in\Sigma$ set
\[
T_\sigma=T_\sigma(\UU)=\sum_{j=1}^m\sigma(e_j)U_j.
\]
By 
\cite[Lemma~9.13.3]{Stacks}, the matrix
$(\sigma(e_j))_{\sigma\in\Sigma,\,1\leq j\leq m}$
is invertible over $M$. Thus, the $T_\sigma$ are obtained
from the $U_j$ by an invertible linear change of variables
over $M$. In particular, the $T_\sigma$ are algebraically
independent over $M$ and
$M(\UU)=M(T_\sigma:\sigma\in\Sigma)$.

For $\sigma\in\Sigma$, let $P_\sigma$ be the splitting
field of $f^\sigma(T_\sigma,X)$ over $M(\UU)$, and let
$F_\sigma$ be its splitting field over $\sigma(E)(T_\sigma)$.
The isomorphism $E(t)\to\sigma(E)(T_\sigma)$ extending
$\sigma$ and sending $t$ to $T_\sigma$ extends to
an isomorphism $\hat F\to F_\sigma$ of splitting fields.
Since $\hat F/E$ is regular, so is $F_\sigma/\sigma(E)$. Since $M/\sigma(E)$ is algebraic, $F_\sigma$ and $M$
are algebraically independent over $\sigma(E)$.
By \cite[Corollary~3.4.8(a)]{FA}, the extension
$MF_\sigma/M$ is regular. Moreover,
\[
P_\sigma=MF_\sigma(T_\tau:
\tau\in\Sigma\setminus\{\sigma\}).
\]
Since $MF_\sigma/M(T_\sigma)$ is algebraic, the
$T_\tau$, $\tau\ne\sigma$, are algebraically independent
over $MF_\sigma$. Thus, $P_\sigma/MF_\sigma$ is purely
transcendental and therefore regular. Furthermore,
\[
    \Gal(P_\sigma/M(\UU))    \cong\Gal(MF_\sigma/M(T_\sigma)).
\]
By \cite[Corollary~3.4.2(a)]{FA},
$P_\sigma/M$ is regular and
by \cite[Lemma~3.4.7]{FA}, $F_\sigma$ and $M$ are
linearly disjoint over $\sigma(E)$. Thus,
\[
\Gal(MF_\sigma/M(T_\sigma))
\cong\Gal(F_\sigma/\sigma(E)(T_\sigma)).
\]
Finally, by \eqref{e1},
\[
\Gal(F_\sigma/\sigma(E)(T_\sigma))
\cong\Gal(\hat F/E(t))\cong S_d.
\]
For each $\sigma\in\Sigma$, let $R_\sigma=\prod_{\tau\in\Sigma\setminus\{\sigma\}}MF_\tau$, where the empty compositum is understood to be $M$.
Since $R_\sigma/M(T_\tau:\tau\ne\sigma)$ is algebraic
and the $T_\tau$, $\tau\in\Sigma$, are algebraically
independent over $M$, the element $T_\sigma$ is
transcendental over $R_\sigma$.
Since $MF_\sigma/M(T_\sigma)$ is finite,
$MF_\sigma$ and $R_\sigma$ are algebraically independent
over $M$. As $MF_\sigma/M$ is regular, by
\cite[Lemma~3.4.7]{FA}, the fields $MF_\sigma$ and
$R_\sigma$ are linearly disjoint over $M$.
By \cite[Lemma 3.1.3]{FA},
$MF_\sigma$ and $R_\sigma(T_\sigma)$ are linearly
disjoint over $M(T_\sigma)$.
Since
\[
    M(T_\sigma)\subseteq M(\UU)
    \subseteq R_\sigma(T_\sigma)
\]
and $P_\sigma=MF_\sigma M(\UU)$, again by \cite[Lemma 3.1.3]{FA}, $P_\sigma$ and
$R_\sigma(T_\sigma)$ are linearly disjoint over $M(\UU)$.
Since $R_\sigma(T_\sigma)$ is the compositum over
$M(\UU)$ of the fields $P_\tau$ with $\tau\ne\sigma$,
the family $(P_\sigma)_{\sigma\in\Sigma}$ is linearly
disjoint over $M(\UU)$.
Set 
\[
N=\prod_{\sigma\in\Sigma}P_\sigma, \qquad F(\UU,X)=\prod_{\sigma\in\Sigma}f^\sigma(T_\sigma,X).
\] 
Then $N$ is the splitting field of $F(\UU,X)$ over
$M(\UU)$. Furthermore, by
\cite[Lemma~3.1.8(a)]{FA}, 
\begin{equation}\label{eq:product}
\Gal(N/M(\UU))
\cong\prod_{\sigma\in\Sigma}S_d.
\end{equation}
Since $\Gal(M/\Q)$ permutes the factors, we have
$F\in\Q[\UU,X]$. Each factor $f^\sigma(T_\sigma,X)$
is separable of degree $d$ in $X$. Since $\Gal(P_\sigma/M(\UU))\cong S_d$, this group acts
transitively on the roots of $f^\sigma(T_\sigma,X)$,
and hence $f^\sigma(T_\sigma,X)$ is irreducible over $M(\UU)$. Let $\sigma\neq \tau$. We claim that $f^\sigma(T_\sigma,X)$ and $f^\tau(T_\tau,X)$ have no common roots. Indeed, by linear
disjointness, 
$P_\sigma\cap P_\tau=M(\UU)$.
Thus, a common root of two distinct factors would
belong to $M(\UU)$, contradicting their irreducibility
and $d\geq2$. It follows that $F(\UU, X)$ is separable in $X$.

By \cite[Proposition~18.1.5]{FA}, there exists a separable
Hilbert subset $H$ of $M^m$ such that
\begin{equation}\label{e2}
\Gal(F(\uu,X),M)\cong\Gal(N/M(\UU))
\end{equation}
for every $\uu\in H$. We may assume that
$D(T_\iota(\uu))\ne0$ for every $\uu\in H$.
By \cite[Corollary~13.2.3]{FA}, $H$ contains a separable
Hilbert subset of $\Q^m$. Since $\Q$ is Hilbertian,
choose $\uu\in H\cap\Q^m$ and set $a=T_\iota(\uu)$. Then $a\in E$.
For $\sigma\in\Sigma$, let $W_\sigma$ be the
splitting field of $f^\sigma(\sigma(a),X)$ over $M$,
and let $N_0=\prod_{\sigma\in\Sigma}W_\sigma$.
Since $T_\sigma(\uu)=\sigma(a)$, the splitting field
of $F(\uu,X)$ over $M$ is $N_0$.
As $M/\Q$ is Galois and $F(\uu,X)\in\Q[X]$,
the extension $N_0/\Q$ is Galois. Since $D(a)\ne0$, the polynomial $f(a,X)$ and hence
each of its conjugates $f^\sigma(\sigma(a),X)$
is separable of degree $d$.
Restriction to the fields $W_\sigma$ and the permutation
actions on the roots of $f^\sigma(\sigma(a),X)$ induce
embeddings
\[
\Gal(N_0/M)
\to
\prod_{\sigma\in\Sigma}\Gal(W_\sigma/M)
\to
\prod_{\sigma\in\Sigma}S_d.
\]
By \eqref{eq:product} and \eqref{e2},
$\Gal(N_0/M)\cong \prod_{\sigma\in\Sigma}S_d$. 
Since the first and last groups have the same finite
order, both embeddings are isomorphisms. In particular, for every $\sigma\in\Sigma$,
\begin{equation}\label{eq:product-specialized}
    \Gal(W_\sigma/M)\cong S_d.
\end{equation}
Furthermore, for $\sigma\ne\tau$, restriction maps
$\Gal(N_0/W_\tau)$ onto $\Gal(W_\sigma/M)$.
Hence,
\begin{equation}\label{eq:intersection}
    W_\sigma\cap W_\tau=M.
\end{equation}

Let $\beta$ be a root of $f(a,X)$ and set $L=E(\beta)$.
Since $D(a)\ne0$, we have $C(L)\ne\emptyset$.
Taking $\sigma=\iota$ in \eqref{eq:product-specialized},
we obtain $\Gal(W_\iota/M)\cong S_d$.
Since $W_\iota$ is the splitting field of the separable
polynomial $f(a,X)$ of degree $d$ over $M$,
this group acts transitively on its roots.
Thus, $f(a,X)$ is irreducible over $M$ and therefore also over $E$. Hence,
\begin{equation}\label{eq:degrees}
    [L:E]=[ML:M]=d,\qquad L\cap M=E.
\end{equation}
Since restriction maps $\Gal(N_0/M)$ onto
$\Gal(W_\iota/M)$, the former acts as the full
symmetric group on the roots of $f(a,X)$.
Consequently, the action of $\Gal(N_0/E)$ on these
roots induces an epimorphism
$\rho:\Gal(N_0/E)\to S_d$. Since $L=E(\beta)$, we have
$\Gal(N_0/L)=\rho^{-1}(S_{d-1})$,
where $S_{d-1}$ is the stabilizer of $\beta$ in $S_d$.
Since $S_{d-1}$ is a maximal subgroup of $S_d$, by Galois
correspondence there is no field strictly between $E$ and $L$.

Let $b\in L\setminus E$. Then $E(b)=L$.
Assume that $E\nsubseteq\Q(b)$. By Galois correspondence,
there exists $g\in\Gal(N_0/\Q(b))$ whose restriction $\sigma$ to $E$
satisfies $\sigma\neq\iota$.
Since $L\subseteq W_\iota$ and $g(L)\subseteq W_\sigma$,
by \eqref{eq:intersection} and \eqref{eq:degrees},
\[
b\in L\cap g(L)
\subseteq L\cap W_\iota\cap W_\sigma
=L\cap M=E,
\]
a contradiction. Thus $E\subseteq\Q(b)$ and
$\Q(b)=E(b)=L$.
\end{proof}

\begin{theorem}\label{thm:main}
There exists a PAC field $K\subseteq\Qbar$ whose proper
subfields form an ascending chain of number fields.
In particular, $K$ is a minimal PAC field of characteristic zero.
\end{theorem}

\begin{proof}
Enumerate the nonconstant absolutely irreducible polynomials
in $\Q[X,Y]$ as $(f_n)_{n\geq0}$.
Construct a sequence of number fields
\[
    \Q=E_0\subseteq E_1\subseteq\cdots\subseteq\Qbar
\]
by applying Lemma~\ref{l1} at each stage to the affine
curve $f_n(X,Y)=0$ over $E_n$. Thus, $f_n$ has a zero in
$E_{n+1}^2$ and
\begin{equation}\label{eq:tower}    \Q(b)=E_{n+1}\qquad\text{for every }b\in E_{n+1}\setminus E_{n}.    
\end{equation}
Set $K=\bigcup_{n\geq0}E_n$. By construction, every absolutely irreducible plane
curve defined over $\Q$ has a $K$-rational point.
Thus, by \cite[Theorem~12.2.3]{FA}, $K$ is PAC.
For every $b\in K$, let $j=\min\{n\geq0:b\in E_n\}$.
If $j=0$, then $\Q(b)=E_0$. Otherwise,
by \eqref{eq:tower}, $\Q(b)=E_j$.
Since every subfield $F$ of $K$ satisfies
\[
F=\bigcup_{b\in F}\Q(b),
\]
we have $F=\bigcup_{n\in I}E_n$, where $I=\{n\geq0:E_n\subseteq F\}$. If $I$ is unbounded, then $F=K$.
Otherwise, $F=E_{\max I}$. Finally, no number field is PAC (e.g.,
\cite[Corollary~12.5.5]{FA}).
Thus, $K/\Q$ is infinite, and since every proper subfield
of $K$ is a number field, $K$ is a minimal PAC field.
\end{proof}

\begin{remark}
Recall that an infinite algebraic extension $K/F$ is a
\emph{J\'onsson extension} if every proper intermediate
field is finite over $F$ \cite{GH}.
Thus, Theorem~\ref{thm:main} establishes the existence
of a \textnormal{PAC} field which is a J\'onsson extension of $\Q$.
\end{remark}

\section{A connection between Problems 36.2.1 and 36.2.2(b)}

Problem~36.2.2(b) of \cite{FA} asks whether there exists
an infinite field of finite transcendence degree over
its prime field which is neither formally real nor PAC
and all of whose Henselian closures are separably closed.
The following theorem establishes a connection between
Problems~36.2.1 and~36.2.2(b).

\begin{theorem}\label{thm:connection}
Let $K$ be a minimal \textnormal{PAC} field. Then 
\begin{enumerate}
\item $K$ has finite transcendence degree
over its prime field.
\item If $K$ has positive characteristic and is not
algebraic over a finite field, then $K$ contains an
infinite proper subfield of finite transcendence degree
over its prime field which is neither formally real
nor \textnormal{PAC} and all of whose Henselian closures
are separably closed. In particular, a positive-characteristic
solution to Problem~36.2.1 yields a solution to
Problem~36.2.2(b).
\end{enumerate} 

\end{theorem}

\begin{proof}
Suppose that $K$ is a minimal PAC field of infinite
transcendence degree over its prime field $k$ and let $x\in K$ be transcendental over $k$.
Starting with $E_0=k$, construct an ascending sequence
of finitely generated extensions $E_n/k$ inside $
K$
such that $x$ is transcendental over each $E_n$. At step $n$, let $C_n$ be an absolutely irreducible
affine plane curve over $E_n$ and let $M_n$ be the
algebraic closure of $E_n(x)$ in $K$.
Since $K/k$ has infinite transcendence degree and
$E_n/k$ is finitely generated, we have $M_n\ne K$.
Since $K$ is PAC, the curve $C_n$ has a simple
$K$-rational point (cf.\ \cite[proof of Theorem~3.4]{FJ1976}). Moreover, every PAC field is ample (e.g., \cite[p.~475]{J}). Thus, by
\cite[Theorem~1]{Fehm2010}, applied to the identity
map on $C_n$ over $K$, there exists
$P_n\in C_n(K)\setminus C_n(M_n)$.
Set $E_{n+1}=E_n(P_n)$. Since
\[
\operatorname{trdeg}_{E_n(x)}E_n(x,P_n)=1
\quad\text{and}\quad
\operatorname{trdeg}_{E_n}E_{n+1}=1,
\]
the element $x$ remains transcendental over $E_{n+1}$.
Since each $E_n$ is countable, we may arrange, by a
diagonal enumeration, that every absolutely irreducible
affine plane curve defined over some $E_n$ is eventually
considered. By \cite[Theorem~12.2.3]{FA}, $E=\bigcup_{n\geq0}E_n$
is PAC. Since $x\notin E$, this contradicts the
minimality of $K$ and concludes the proof of the first part.

Now assume that $K$ is a minimal PAC field of
characteristic $p>0$ which is not algebraic over
$\mathbb F_p$. Since $K^p\cong K$, minimality implies
that $K$ is perfect. Let $r=\operatorname{trdeg}_{\mathbb F_p}K$. By the first part,
$0<r<\infty$. Let $t_1,\ldots,t_r$ be a transcendence
basis of $K$ over $\mathbb F_p$ and set
\[
F=K\cap\mathbb F_p(t_1,\ldots,t_r)^{\mathrm{sep}},
\]
where the separable closure is taken inside a fixed
algebraic closure of $K$.
Since $t_1^{1/p}\in K\setminus F$, we have
$F\subsetneq K$. Moreover, the perfect closure of $F$
is $K$. By minimality, $F$ is not PAC. However, by
\cite[Remark~2.7(a)]{GJ2001}, every Henselian closure
of $F$ is separably closed. Since
$
\operatorname{trdeg}_{\mathbb F_p}F=r>0
$
and $F$ has positive characteristic, $F$ is infinite
and not formally real. 
\end{proof}

\section{Noninjective Melnikov self-covers of
\texorpdfstring{$\Fw$}{F-omega}}

Recall (e.g., \cite[Section~28.5]{FA}) that the \emph{Melnikov group} of a profinite group $G$ is defined by
\[
\M(G)=
\bigcap_{\substack{N\trianglelefteq_o G\\
G/N\text{ finite simple}}}N,
\]
where $N\trianglelefteq_o G$ means that $N$ is an open normal
subgroup of $G$.  An epimorphism $\pi:G\to H$ is a
\emph{Melnikov cover} if $\ker\pi\leq \M(G)$.
Let $\Fw$ denote the free profinite group of countably infinite
rank. Fried and Jarden~\cite[Problem~36.2.26]{FA} ask whether,
given two Melnikov covers
$\varphi_i:\Fw\to\Fw, i=1,2$,
there necessarily exists an isomorphism
$\theta:\Fw\to\Fw$ such that $\varphi_2\circ\theta=\varphi_1$. We answer this question negatively. 

For a finite group $G$ we denote by $G^{(\infty)}$ the perfect core of $G$ (e.g., \cite[p.~1422]{MS}). Recall (e.g., \cite[p.~521]{FA}) that the fiber product of two homomorphisms
$\alpha:B\to A$ and $\gamma:C\to A$ of profinite groups is
defined by
\[
B\times_A C=\{(b,c)\in B\times C: \alpha(b)=\gamma(c)\}.
\]
All homomorphisms of profinite groups are assumed
to be continuous.

\begin{lemma}\label{lem:domain}
Let $\pi:G\to H$ be a Melnikov cover of finite
groups with perfect kernel $N$ and let $a:G'\to G$
be an epimorphism of finite groups. Then there exist a finite
group $H'$, a Melnikov cover $\pi':G'\to H'$
with perfect kernel $N'$, and an epimorphism
$b:H'\to H$ such that
$b\circ\pi'=\pi\circ a$ and $a(N')=N$.
\end{lemma}

\begin{proof}
Set
$D=\M(G')\cap a^{-1}(N)$ and $N'=D^{(\infty)}$.
By \cite[Lemma~28.5.4]{FA} and since
$N\leq\M(G)$, we have $a(D)=N$.
Since $N$ is perfect and $a|_D:D\to N$ is an epimorphism, we have
$a(N')=N^{(\infty)}=N$.
Since $N'$ is characteristic in $D$ and 
$D\trianglelefteq G'$, we have
$N'\trianglelefteq G'$. Furthermore, $N'$ is perfect.
Set $H'=G'/N'$ and let $\pi':G'\to H'$
be the quotient map. Since $N'\leq\M(G')$, the map $\pi'$
is a Melnikov cover. Since
$N'\leq a^{-1}(N)=\ker(\pi\circ a)$,
the map $\pi\circ a$ induces an epimorphism
$b:H'\to H$ satisfying
$b\circ\pi'=\pi\circ a$.
\end{proof}

\begin{lemma}\label{lem:codomain}
Let $\pi:G\to H$ be a Melnikov cover of finite
groups with perfect kernel $N$ and let $b:H'\to H$
be an epimorphism of finite groups. Set $D=G\times_H H'$. Then the projection
$
\pi':D\to H'
$
is a Melnikov cover with perfect kernel $N'$, and the projection
$a:D\to G$ restricts to an isomorphism
$N'\xrightarrow{\sim}N$.
\end{lemma}

\begin{proof}
Since $\pi$ and $b$ are epimorphisms,
both projections of $D$ are epimorphisms. Set
$N'=\ker\pi'$ and $B=\ker a$. Then
$N'=N\times\{1\}$ and $B=\{1\}\times\ker b$.
Thus, $a$ restricts to an isomorphism $N'\cong N$,
so $N'$ is perfect, and $[N',B]=1$.
By \cite[Lemma~28.5.4]{FA},
$a(\M(D))=\M(G)$. Since $a(N')=N\leq\M(G)$,
we have
$N'\leq \M(D)B$.
Using $\M(D)\trianglelefteq D$ and $[N',B]=1$, we obtain
\[
N'=[N',N']
\leq [N',\M(D)B]
\leq \M(D),
\]
showing that $\pi'$ is a Melnikov cover.
\end{proof}

Recall (e.g., \cite[p.~176]{NS}) that a profinite group $G$ is \emph{topologically perfect}
if $\overline{[G,G]}=G$.

\begin{theorem}\label{thm:lift}
Let $\pi_0:G_0\to H_0$ be a Melnikov cover of
finite groups with perfect kernel $N_0$. Then there exist a Melnikov
cover $\pi:G\to H$ and epimorphisms
$u:G\to G_0$ and $v:H\to H_0$
such that $G\cong\Fw\cong H,
v\circ\pi=\pi_0\circ u$,
and $\ker\pi$ is topologically perfect with
$u(\ker\pi)=N_0$.
\end{theorem}

\begin{proof}
Starting with $\pi_0:G_0\to H_0$, we inductively construct
a commutative inverse system of epimorphisms of finite groups
\[
\begin{array}{ccccc}
G_0&\xleftarrow{a_0}&G_1&\xleftarrow{a_1}&\cdots\\
{\scriptstyle\pi_0}\downarrow&&
{\scriptstyle\pi_1}\downarrow&&\\
H_0&\xleftarrow{b_0}&H_1&\xleftarrow{b_1}&\cdots
\end{array}
\]
such that, with $N_i=\ker\pi_i$,
\[
N_i\leq\M(G_i),\qquad
[N_i,N_i]=N_i,\qquad
a_i(N_{i+1})=N_i.
\]
Assume that $\pi_i:G_i\to H_i$ has been constructed.
Enumerate, up to isomorphism fixing the source group, the finitely many embedding
problems
\[
\mathcal E_j=(f_j:X_j\to A_j,\ g_j:B_j\to A_j),
\qquad j=1,\ldots,r,
\]
where $X_j\in\{G_i,H_i\}$, $A_j$ and $B_j$ are finite groups,
and $|B_j|\leq i+1$. Set
\[
(U_0,V_0,\rho_0)=(G_i,H_i,\pi_i),\qquad
K_0=N_i,\qquad
p_0=\id_{G_i},\quad q_0=\id_{H_i}.
\]
For each $j=1,\ldots,r$, we construct a commutative diagram
\[
\begin{array}{ccccc}
U_j&\xrightarrow{c_j}&U_{j-1}&\xrightarrow{p_{j-1}}&G_i\\
{\scriptstyle\rho_j}\downarrow&&
{\scriptstyle\rho_{j-1}}\downarrow&&
{\scriptstyle\pi_i}\downarrow\\
V_j&\xrightarrow{d_j}&V_{j-1}&\xrightarrow{q_{j-1}}&H_i
\end{array}
\]
of epimorphisms, with
\[
p_j=p_{j-1}\circ c_j,\qquad
q_j=q_{j-1}\circ d_j,
\]
as follows.
\begin{enumerate}
\item $X_j=G_i$.
Set
$
U_j=U_{j-1}\times_{A_j}B_j$,
where the fiber product is formed with respect to
$f_j\circ p_{j-1}$ and $g_j$.
Let $c_j:U_j\to U_{j-1}$ and $h_j:U_j\to B_j$
be the natural projections, both of which are epimorphisms.
Applying Lemma~\ref{lem:domain} to the Melnikov cover
$\rho_{j-1}:U_{j-1}\to V_{j-1}$ and the epimorphism
$c_j:U_j\to U_{j-1}$, we obtain a finite group $V_j$,
a Melnikov cover $\rho_j:U_j\to V_j$ with perfect
kernel $K_j$, and an epimorphism $d_j:V_j\to V_{j-1}$
such that
$d_j\circ\rho_j=\rho_{j-1}\circ c_j$ and $c_j(K_j)=K_{j-1}$.
By the definition of the fiber product,
\[
g_j\circ h_j
=f_j\circ p_{j-1}\circ c_j
=f_j\circ p_j.
\]
\item $X_j=H_i$.
Set
$V_j=V_{j-1}\times_{A_j}B_j$,
where the fiber product is formed with respect to
$f_j\circ q_{j-1}$ and $g_j$.
Let $d_j:V_j\to V_{j-1}$ and $h_j:V_j\to B_j$
be the natural projections, both of which are epimorphisms.
Applying Lemma~\ref{lem:codomain} to the Melnikov cover
$\rho_{j-1}:U_{j-1}\to V_{j-1}$ and the epimorphism
$d_j:V_j\to V_{j-1}$, we obtain a finite group
$U_j=U_{j-1}\times_{V_{j-1}}V_j$,
a Melnikov cover $\rho_j:U_j\to V_j$ with perfect
kernel $K_j$, and an epimorphism $c_j:U_j\to U_{j-1}$
such that
$d_j\circ\rho_j=\rho_{j-1}\circ c_j$
and $c_j$ restricts to an isomorphism $K_j\cong K_{j-1}$.
By the definition of the fiber product,
\[
g_j\circ h_j
=f_j\circ q_{j-1}\circ d_j
=f_j\circ q_j.
\]
\end{enumerate}
Thus, for each $j=1,\ldots,r$, the map $\rho_j$ is a
Melnikov cover with perfect kernel $K_j$ satisfying
$c_j(K_j)=K_{j-1}$.
Fix $j\in\{1,\ldots,r\}$ and set
\[
(W_k,\lambda_k)=
\begin{cases}
(U_k,p_k), & \text{if } X_j=G_i,\\
(V_k,q_k), & \text{if } X_j=H_i,
\end{cases}
\qquad k=j,\ldots,r.
\]
Let $s_j:W_r\to W_j$ be the corresponding transition
epimorphism. Then
$\lambda_r=\lambda_j\circ s_j$
and therefore
\[
g_j\circ h_j\circ s_j
=f_j\circ\lambda_j\circ s_j
=f_j\circ\lambda_r.
\]
Set
\[
(G_{i+1},H_{i+1},\pi_{i+1})=(U_r,V_r,\rho_r),
\qquad
a_i=p_r,\quad b_i=q_r.
\]
By construction, $\pi_{i+1}$ is a Melnikov cover with
perfect kernel $N_{i+1}=K_r$, and
\[
b_i\circ\pi_{i+1}=\pi_i\circ a_i,\qquad
a_i(N_{i+1})=N_i.
\]
Moreover, for each $j=1,\ldots,r$, the epimorphism
$\psi_j=h_j\circ s_j$ satisfies
\[
\begin{cases}
g_j\circ\psi_j=f_j\circ a_i, & \text{if } X_j=G_i,\\
g_j\circ\psi_j=f_j\circ b_i, & \text{if } X_j=H_i,
\end{cases}
\]
where the domain of $\psi_j$ is $G_{i+1}$ or $H_{i+1}$,
respectively.
This completes the inductive step.

Set
\[
G=\varprojlim G_i,\qquad
H=\varprojlim H_i,\qquad
N=\varprojlim N_i,
\]
and denote the natural projections by $u_i:G\to G_i$
and $v_i:H\to H_i$.
Let $X\in\{G,H\}$ and write
\[
(X_i,w_i,t_i)=
\begin{cases}
(G_i,u_i,a_i), & \text{if } X=G,\\
(H_i,v_i,b_i), & \text{if } X=H.
\end{cases}
\]
Consider a finite embedding problem
$(f:X\to A,\ g:B\to A)$.
Since $\ker f$ is open in $X$ and
\[
\ker w_{i+1}\leq\ker w_i,\qquad
\bigcap_{i\geq0}\ker w_i=\{1\},
\]
by \cite[Lemma~1.2.2(a)]{FA} there exists
$i\geq |B|-1$ such that $\ker w_i\leq\ker f$.
Thus, $f$ induces an epimorphism $f_i:X_i\to A$
such that $f=f_i\circ w_i$. Since $|B|\leq i+1$, the embedding problem
$(f_i:X_i\to A,\ g:B\to A)$ is, up to isomorphism,
one of the embedding problems treated at the $i$-th
inductive step. Hence, by construction, there exists
an epimorphism $h:X_{i+1}\to B$ satisfying
$g\circ h=f_i\circ t_i$.
Thus, $h\circ w_{i+1}:X\to B$ is an epimorphism and
\[
g\circ h\circ w_{i+1}
=f_i\circ t_i\circ w_{i+1}
=f_i\circ w_i
=f.
\]
Therefore, every finite embedding problem for $G$
and for $H$ admits a proper solution.
By \cite[Lemma~1.2.2(a)]{FA}, every open normal subgroup
of $X$ contains $\ker w_i$ for some $i\geq0$.
Since $X/\ker w_i\cong X_i$ is finite, there are only
finitely many subgroups of $X$ containing $\ker w_i$.
Hence, $X$ has at most countably many open normal subgroups.
Moreover, $X$ is not finitely generated, since every
finite group is a quotient of $X$.
Taking $\mathcal C$ to be the formation of all finite
groups, we have $\operatorname{Im}(X)=\mathcal C$,
and $X$ has the embedding property. Therefore,
by \cite[Theorem~27.8.1]{FA}, $X\cong\Fw$.
Thus,
$
G\cong\Fw\cong H$.
By \cite[Corollary~1.1.5]{FA}, the maps $\pi_i$
induce an epimorphism $\pi:G\to H$. Let $i\geq0$.
By the definition of $\pi$, we have
\[
\ker\pi=\varprojlim\ker\pi_i
=\varprojlim N_i=N.
\]
Since $a_i(N_{i+1})=N_i$, the natural
projections $u_i|_N:N\to N_i$ are epimorphisms.
Since $N_i$ is perfect,
\[
N_i=[N_i,N_i]=u_i([N,N])
\leq u_i(\overline{[N,N]})\leq u_i(N)=N_i.
\]
Thus, $u_i(\overline{[N,N]})=u_i(N)$ and therefore $N\leq \overline{[N,N]}\ker u_i$. By \cite[Lemma~1.2.2(b)]{FA},
\[
N\leq\bigcap_{i\geq0}\overline{[N,N]}\ker u_i
=\overline{[N,N]}\left(\bigcap_{i\geq0}\ker u_i\right)=\overline{[N,N]}\leq N.
\]
Thus,
$\overline{[N,N]}=N$, i.e., $N$ is topologically perfect.

Let $S$ be a finite simple group and let $\eta:G\to S$ be an epimorphism. Then $\eta=\eta_i\circ u_i$ for some epimorphism
$\eta_i:G_i\to S$. Since $N_i\leq\M(G_i)$,
we have
$\eta(N)=\eta_i(N_i)=1$. Thus,
$N\leq\M(G)$, i.e., $\pi$ is a
Melnikov cover. Finally, $v_0\circ\pi=\pi_0\circ u_0$ and $u_0(N)=N_0$,
as required.
\end{proof}

Let $S_5$ and $A_5$ denote the symmetric and alternating
groups on five letters, respectively, and let $C_2$
denote the cyclic group of order two.

\begin{corollary}\label{cor:selfcover}
There exists a noninjective Melnikov cover
$\varphi:\Fw\to\Fw$.
In particular, Problem~36.2.26 of \cite{FA}
has a negative answer.
\end{corollary}

\begin{proof}
Let $\pi_0:S_5\to C_2$ be the sign homomorphism.
Since $A_5$ is the unique maximal normal subgroup
of $S_5$ (e.g., \cite[Corollary~4.37]{Milne}), we have
$
\ker\pi_0=A_5=\M(S_5)$.
Since $A_5$ is nonabelian simple, it is perfect.
Thus, $\pi_0$ is a Melnikov cover with nontrivial
perfect kernel. By Theorem~\ref{thm:lift}, there exists a Melnikov
cover $\pi:G\to H$ with $G\cong\Fw\cong H$ and
topologically perfect kernel mapping onto $A_5$.
Identifying $G$ and $H$ with $\Fw$ yields a
noninjective Melnikov cover $\varphi:\Fw\to\Fw$
with nontrivial topologically perfect kernel. Consider now the Melnikov covers
$\varphi_1=\id_{\Fw}$ and $\varphi_2=\varphi$, and assume there exists an isomorphism $\theta:\Fw\to\Fw$
with $\varphi_2\circ\theta=\varphi_1$. Then
$\varphi_2=\theta^{-1}$ is injective, a contradiction.
\end{proof}

\section*{Declaration on the use of generative AI}
The author used ChatGPT-6.2 Astra (OpenAI) to explore proof strategies, check
intermediate arguments, identify relevant references, and draft and
revise portions of the manuscript. The author takes full responsibility
for the mathematical results, proofs, and citations.

\end{document}